\documentclass[11pt,a4paper]{article}
\usepackage[T1]{fontenc}
\usepackage{lmodern}
\usepackage{amsmath,amssymb,amsthm,mathtools}
\usepackage[margin=27mm,footskip=12mm]{geometry}
\usepackage{microtype}
\usepackage{enumitem}
\usepackage{needspace}
\usepackage[hidelinks]{hyperref}
\usepackage{bookmark}
\ifdefined\pdfgentounicode
  \input{glyphtounicode}
\fi
\hypersetup{pdftitle={A strictly convex C\unichar{178} energy hypersurface in R\unichar{8308} without elliptic Reeb orbits},
 pdfauthor={Taisuke Shibata}}
\setlist[enumerate]{label=\textup{(\roman*)},topsep=4pt,itemsep=3pt,leftmargin=2em}
\allowdisplaybreaks[1]
\numberwithin{equation}{section}
\newtheorem{theorem}{Theorem}[section]
\newtheorem{proposition}[theorem]{Proposition}
\newtheorem{lemma}[theorem]{Lemma}
\newcommand{\R}{\mathbb R}
\newcommand{\C}{\mathbb C}
\newcommand{\Z}{\mathbb Z}
\newcommand{\T}{\mathbb T}
\newcommand{\Id}{\mathrm{Id}}
\newcommand{\eps}{\varepsilon}
\newcommand{\tr}{\operatorname{tr}}
\newcommand{\Fix}{\operatorname{Fix}}
\newcommand{\supp}{\operatorname{supp}}
\newcommand{\dist}{\operatorname{dist}}
\newcommand{\SL}{\operatorname{SL}}
\newcommand{\diag}{\operatorname{diag}}
\newcommand{\HS}{\mathrm{HS}}
\newcommand{\trans}{\mathsf T}
\title{A strictly convex $C^2$ energy hypersurface in $\R^4$\\ without elliptic Reeb orbits}
\author{Taisuke SHIBATA}
\date{}

\begin{document}
\maketitle

\begin{abstract}
We construct a compact strictly convex energy hypersurface in $\mathbb{R}^4$ of class $C^2$ such that 
every periodic Reeb orbit  is hyperbolic. This gives a counterexample to the longstanding conjecture
that every compact strictly convex $C^2$ hypersurface in
$\mathbb{R}^4$ carries at least one elliptic closed characteristic.

Almost all of the mathematical ideas and proofs in this paper were provided by ChatGPT6 Astra (OpenAI).  For details,
see \hyperlink{ai-note}{\textit{Use of AI}} at the end of the Introduction.
\end{abstract}

\section{Introduction}\label{sec:intro}

Ekeland \cite{E84} asked whether a convex Hamiltonian system
can have an energy surface without elliptic periodic orbits.
The stability conjecture, as stated by Long \cite{Lo}, asserts
that every compact strictly convex $C^2$ hypersurface in $\R^{2n}$,
$n\ge 2$, carries at least one elliptic closed characteristic.
See also \cite[Conjecture~1]{LO}. 

We give a counterexample in $\R^4$. Let $z_j=x_j+\mathrm i y_j$
be the standard coordinates on $\C^2=\R^4$ and set
\[
 \lambda_0=\tfrac12\sum_{j=1}^2(x_j\,dy_j-y_j\,dx_j).
\]
Our main result is the following.

\begin{theorem}\label{thm:main}
There exists a bounded strictly convex domain $U\subset\R^4$
containing the origin such that $\Sigma=\partial U$ is of class $C^2$
with positive definite second fundamental form and every periodic
Reeb orbit of $\lambda_0|_\Sigma$ is hyperbolic.
\end{theorem}

Up to reparametrization, the closed characteristics on $\Sigma$ are
the periodic Reeb orbits of $\lambda_0|_\Sigma$. We call an orbit
elliptic if both eigenvalues of its linearized Poincar\'e return map
lie on the unit circle, and hyperbolic if neither does.

The conjecture is known under various pinching conditions
\cite{E86,W10,Li}, symmetry assumptions \cite{DDE,Ar,LWZ}, or both
\cite{Li12,LLL}. For related results on dynamically convex Reeb flows
with symmetries, see \cite{AM1,LiZ}. For results on lens spaces, see
\cite{HS,Sch,AM3,Sh,Fe}.

Long and Zhu \cite[Theorem~1.2]{LZ} proved the conjecture when there
are only finitely many geometrically distinct closed characteristics.
 For related results, see
\cite{HO,AM2,LLW,CGG} and, in $\R^6$, \cite{W09,W14,LO,DQ}.

Every smooth compact star-shaped hypersurface in $\R^4$ carries either
exactly two or infinitely many simple Reeb orbits
\cite[Corollary~1.3]{CHHL2}. If there are exactly two, both are
irrationally elliptic \cite[Theorem~1.2]{CHHL1}. For earlier results
in the strictly convex case, see \cite{HWZ,Lo00,WHL}, and in the
non-degenerate case, see \cite{HT}.

\Needspace{14\baselineskip}
\pdfbookmark[2]{Idea of the proof}{intro.outline}
\subsection*{Idea of the proof}

An irrational ellipsoid in $\R^4$ has exactly two simple periodic
Reeb orbits, both of which are elliptic. We modify the ellipsoid in
a neighborhood of each orbit. As we show in Section~\ref{sec:graph},
it suffices to construct two Hamiltonians on the disk whose time-one
maps have only hyperbolic periodic points. To preserve strict convexity,
we need a uniform positive lower bound on the Hessians of the
Hamiltonians in the disk variables.

Colin, Ghiggini and Honda \cite[Theorem~2.5.2]{CGH} showed how to
eliminate elliptic Reeb orbits in the interior of a mapping torus
up to a given bound on their intersection number with a fiber.
Bao and Honda \cite[Section~2]{BH} gave a similar construction for
orbits of action below a given bound. Here we need to treat all
periods. The main question is how much we have to change the
Hessian at each step.

The key estimate is given in Lemma~\ref{lem:linear}. After a
preliminary perturbation, we may assume that the return matrix of
each orbit under consideration has no eigenvalue $1$. Let $q$ be
the least period of an elliptic orbit. We add $s\Id$ to the Hessian
along the orbit. The rotation angle $\theta(s)$ of the return matrix
satisfies $\theta'(s)\ge q$ as long as the eigenvalues are nonreal.
Thus, by choosing the sign of $s$ appropriately, we can bring both
eigenvalues to $-1$ with $|s|<\pi/q$. If both eigenvalues are already
$-1$, we take $s=0$. An arbitrarily small further perturbation makes
the orbit negative hyperbolic.

In Section~\ref{sec:local}, we perturb all elliptic orbits with least
periods in $[Q,2Q)$ simultaneously. We choose the perturbation so
that it creates no new periodic points of period less than $2Q$.
Since the perturbations have disjoint supports,
the change in the spatial Hessian is bounded by $\pi/Q+\eps$,
independently of the number of orbits. In Section~\ref{sec:disk},
we first treat periods one and two separately. We then take
$Q=3,6,12,\ldots$, so that the sum of the terms $\pi/Q$ is $2\pi/3$.

\Needspace{10\baselineskip}
\pdfbookmark[2]{Use of AI}{intro.aiuse}
\subsection*{\hypertarget{ai-note}{Use of AI}}

I made extensive use of ChatGPT6 Astra (OpenAI) in developing the proof
and writing this paper. In particular, ChatGPT6 Astra suggested most of
the mathematical ideas in the proof. My own contribution was small.

The basic idea of the construction comes from the work of Colin,
Ghiggini and Honda \cite{CGH}. Four or five years ago, when I first
read their argument for eliminating elliptic periodic orbits, I
wondered whether one could construct a counterexample to the stability
conjecture by repeating the procedure infinitely many times and
passing to the limit. I remember mentioning this idea to a few people.

At the time, however, I thought that the limit would probably lack
the required regularity and that this might explain why no such
construction was known. I worked on the problem for two or three weeks
and then gave up.

Recently, I asked ChatGPT6 Astra to try this approach. To my surprise,
it worked. The proof is much more technical than I had expected.
I do not think I could have found it on my own.

My main role was to read and understand the arguments given by
ChatGPT and to rewrite them in a way that I hope is easier to follow.
I also made some changes to the organization of the proof and to
the references.

I would welcome any comments or questions.

\Needspace{12\baselineskip}
\section{Convex hypersurfaces and Hamiltonians on the disk}\label{sec:graph}
\subsection{The two Hamiltonians}

Let $\T=\R/\Z$ and let $D=\{w\in\R^2\mid |w|\le1\}$ be the closed
unit disk. We write $w=(x,y)$, $J(x,y)=(-y,x)$ and $R_\theta=\exp(\theta J)$.
For a Hamiltonian $H\in C^2(\T\times D)$, we consider the equation
\begin{equation}\label{eq:ham}
 \dot w(t)=X_H(t,w(t)),\qquad
 X_H=J\nabla_wH=(-\partial_y H,\partial_x H).
\end{equation}
Here $\nabla_wH$ and $D_w^2H$ denote the gradient and the Hessian
of $H(t,\cdot)$ with $t$ fixed.

Throughout this paper, we assume that $H(t,w)=\pi\beta|w|^2$ near
$\partial D$ for some irrational number $\beta$. In this case, the
time-one map $f_H\colon w(0)\mapsto w(1)$ of \eqref{eq:ham} is an
area-preserving $C^1$ diffeomorphism of $D$ and agrees with
$R_{2\pi\beta}$ near $\partial D$. By a point of period $m$ we mean
a point of $\Fix(f_H^m)$. Its least period may be a proper divisor
of $m$. For a point $p$ of least period $q$, we call $Df_H^q(p)$
its return matrix. We use the same definitions of ellipticity and
hyperbolicity as in the Introduction.

Fix an irrational number $\alpha$ with $3/4<\alpha<1$.
We will use the following proposition.

\begin{proposition}\label{prop:disk}
For each $\beta\in\{\alpha,\alpha^{-1}\}$, there exists a
Hamiltonian $H\in C^2(\T\times D)$ such that
\[
   H(t,w)=\pi\beta |w|^2 \ \text{for } |w|\ge 4/5,\qquad
   D_w^2 H(t,w)\ge (\pi/5)\Id \ \text{on } \T\times D,
\]
and every periodic point of $f_H$ is hyperbolic.
\end{proposition}

We postpone the proof of Proposition~\ref{prop:disk} to
Section~\ref{sec:disk}.

\subsection{The modification of the ellipsoid}

\begin{proof}[Proof of Theorem~\ref{thm:main} assuming Proposition~\ref{prop:disk}]
Let $E(z_1,z_2)=|z_1|^2/\alpha+|z_2|^2$. The Reeb flow on the
ellipsoid $\{E=1\}$ is given by
\[
 (z_1,z_2)\longmapsto(e^{2\mathrm i s/\alpha}z_1,e^{2\mathrm i s}z_2),
 \qquad s\in\R .
\]
Since $\alpha$ is irrational, the only simple periodic orbits are
\[
 \gamma_1=\{(z_1,0)\mid |z_1|=\sqrt\alpha\},\qquad
 \gamma_2=\{(0,z_2)\mid |z_2|=1\}.
\]
For $z_j\ne 0$, let $t_j=t_j(z_j)=\arg z_j/(2\pi)\in\T$.
While $z_1$ goes around the origin once, $z_2$ rotates by
$2\pi\alpha$. Similarly, while $z_2$ goes around the origin once,
$z_1$ rotates by $2\pi/\alpha$. Thus the return maps near $\gamma_1$
and $\gamma_2$ are $R_{2\pi\alpha}$ and $R_{2\pi/\alpha}$, respectively.

Let $H_1$ and $H_2$ be the Hamiltonians given by
Proposition~\ref{prop:disk} for $\beta=\alpha$ and $\beta=1/\alpha$,
respectively. We extend each to $\T\times\C$ using the quadratic
formula that holds near $\partial D$. We will modify the ellipsoid
so that, up to a change of scale, the two return maps are $f_{H_1}$
and $f_{H_2}$.

\medskip
\noindent\textit{Step 1.}
Let $\psi\colon[0,\infty)\to[0,1]$ be a smooth function supported in
$(1/2,3/2)$ and equal to one on $[3/4,5/4]$.
For $0<\rho<1/4$, we define $E_\rho\colon\C^2\to\R$ by
\begin{equation}\label{eq:Erho}
\begin{aligned}
 E_\rho(z_1,z_2)=E(z_1,z_2)
 &{}+\psi(|z_1|)\left(\frac{\rho^2}{\pi\alpha}H_1(t_1(z_1),z_2/\rho)-|z_2|^2\right)\\
 &{}+\psi(|z_2|)\left(\frac{\rho^2}{\pi}H_2(t_2(z_2),z_1/\rho)-\frac{|z_1|^2}{\alpha}\right).
\end{aligned}
\end{equation}
We set each correction term equal to zero where the corresponding
angle is undefined. The first correction is supported in
$\{|z_1|>1/2,\ |z_2|\le4\rho/5\}$ and the second in
$\{|z_2|>1/2,\ |z_1|\le4\rho/5\}$. Thus their supports are disjoint
and $E_\rho$ is of class $C^2$.

We show that $D^2E_\rho$ is positive definite on $\C^2$ for all
sufficiently small $\rho$. Here $D_{z_j}$ denotes differentiation in
the two real variables $x_j,y_j$ with the other coordinate fixed.
On the support of the first correction, each differentiation of
$H_1(t_1(z_1),z_2/\rho)$ with respect to $z_2$ gives a factor of
$1/\rho$. Differentiating twice thus cancels the factor $\rho^2$
in \eqref{eq:Erho}. The first and second derivatives of $t_1$ are
uniformly bounded on this support. Hence
\[
 \begin{aligned}
 D_{z_2}^2(\pi\alpha E_\rho)
 &=2\pi\alpha(1-\psi(|z_1|))\Id
 +\psi(|z_1|)(D_w^2H_1)(t_1(z_1),z_2/\rho)
 \ge(\pi/5)\Id,\\
 D_{z_1}^2(\pi\alpha E_\rho)&=2\pi\Id+O(\rho^2),\qquad
 D_{z_1}D_{z_2}(\pi\alpha E_\rho)=O(\rho).
 \end{aligned}
\]
The inequality follows from Proposition~\ref{prop:disk}.
On the support of the second correction, we obtain the corresponding
estimates for $\pi E_\rho$ by interchanging $z_1$ and $z_2$ and
replacing $\alpha$ and $H_1$ by $1/\alpha$ and $H_2$, respectively.
Outside these supports, $D^2E_\rho=D^2E$.
Since the diagonal blocks have a uniform positive lower bound and
the mixed derivatives tend to zero, the assertion follows.

Let $U_\rho=\{E_\rho<1\}$ and $\Sigma_\rho=\{E_\rho=1\}$.
Since $E_\rho$ is strictly convex and agrees with $E$ near the origin
and outside a compact set, $U_\rho$ is a bounded strictly convex
domain containing the origin. The origin is the only critical point
of $E_\rho$. Thus
$\Sigma_\rho=\partial U_\rho$ is of class $C^2$ and has positive
definite second fundamental form.

\medskip
\noindent\textit{Step 2. }
Let
\[
 V_1=\Sigma_\rho\cap\{|z_2|\le\rho\},\qquad
 V_2=\Sigma_\rho\cap\{|z_1|\le\rho\}.
\]
By \eqref{eq:Erho}, $E=1+O(\rho^2)$ on $\Sigma_\rho$. In particular,
$|z_1|^2=\alpha+O(\rho^2)$ on $V_1$. Thus $\psi(|z_1|)=1$ and
$\psi(|z_2|)=0$ on $V_1$. Similarly, on $V_2$ we have
$\psi(|z_1|)=0$ and $\psi(|z_2|)=1$. Thus the equation $E_\rho=1$
takes the following forms on $V_1$ and $V_2$.
\begin{equation}\label{eq:two-graphs}
 \begin{aligned}
  \pi|z_1|^2&=\pi\alpha-\rho^2H_1(t_1,z_2/\rho) &&\text{on }V_1,\\
  \pi|z_2|^2&=\pi-\rho^2H_2(t_2,z_1/\rho) &&\text{on }V_2.
 \end{aligned}
\end{equation}
The first equation determines $|z_1|$ once $t_1$ and $z_2$ are given.
Thus we can use $(t_1,z_2)$ as coordinates on $V_1$. In the same way,
we use $(t_2,z_1)$ on $V_2$. More precisely, let $\rho D$ denote
the disk of radius $\rho$.
The parametrizations $\Phi_j\colon\T\times(\rho D)\to V_j$ are
\[
 \begin{aligned}
 \Phi_1(t_1,z_2)
 &=\left(e^{2\pi\mathrm i t_1}
       \sqrt{\alpha-\tfrac{\rho^2}{\pi}H_1(t_1,z_2/\rho)},\,z_2\right),\\
 \Phi_2(t_2,z_1)
 &=\left(z_1,\, e^{2\pi\mathrm i t_2}
       \sqrt{1-\tfrac{\rho^2}{\pi}H_2(t_2,z_1/\rho)}\right).
 \end{aligned}
\]
Indeed, the expressions under the square roots are
$\alpha+O(\rho^2)$ and $1+O(\rho^2)$, respectively, uniformly on
$\T\times(\rho D)$. Thus $\psi$ takes the values given above on
the images of $\Phi_1$ and $\Phi_2$, and $E_\rho\circ\Phi_j=1$.

\medskip
\noindent\textit{Step 3.}
We first consider $V_1$. In the coordinates $(t_1,z_2)$, let
\[
 K_1(t_1,z_2)=\rho^2H_1(t_1,z_2/\rho),\qquad z_2=x_2+\mathrm i y_2.
\]
Since $\tfrac12(x_1\,dy_1-y_1\,dx_1)=\pi|z_1|^2dt_1$, it follows
from \eqref{eq:two-graphs} that
\begin{equation}\label{eq:pullback}
 \lambda_1:=\Phi_1^*\lambda_0
  =(\pi\alpha-K_1)\,dt_1+\tfrac12(x_2\,dy_2-y_2\,dx_2).
\end{equation}
We have $d\lambda_1=dx_2\wedge dy_2+dt_1\wedge dK_1$.
Since the term $(\partial_{t_1}K_1)dt_1$ in $dK_1$ does not
contribute to $dt_1\wedge dK_1$, the kernel of $d\lambda_1$ is
generated by
\[
 Y_1=\partial_{t_1}-(\partial_{y_2}K_1)\partial_{x_2}
                      +(\partial_{x_2}K_1)\partial_{y_2}.
\]
On $\T\times(\rho D)$, $K_1=O(\rho^2)$ and both spatial derivatives
of $K_1$ are $O(\rho)$. Hence
\[
 \lambda_1(Y_1)=\pi\alpha-K_1+
 \tfrac12(x_2\partial_{x_2}K_1+y_2\partial_{y_2}K_1)
 =\pi\alpha+O(\rho^2)>0.
\]
The Reeb vector field of $\lambda_1$ is $Y_1/\lambda_1(Y_1)$.
In particular, $t_1$ increases along each Reeb orbit. If we use a
lift of $t_1$ to $\R$ as the time variable, the orbit satisfies
\[
 \frac{dz_2}{dt_1}
 =(-\partial_{y_2}K_1,\partial_{x_2}K_1)(t_1,z_2(t_1))
 =\rho X_{H_1}(t_1,z_2(t_1)/\rho).
\]
Here the last equality follows by differentiating $K_1$ with $t_1$
fixed. Dividing by $\rho$ and applying the same argument to $V_2$,
we obtain
\begin{equation}\label{eq:trajectory}
 \frac{d}{dt_1}\left(\frac{z_2(t_1)}\rho\right)
 =X_{H_1}\left(t_1,\frac{z_2(t_1)}\rho\right),\qquad
 \frac{d}{dt_2}\left(\frac{z_1(t_2)}\rho\right)
 =X_{H_2}\left(t_2,\frac{z_1(t_2)}\rho\right).
\end{equation}
Near the boundary of each disk, the solutions are rigid rotations.
Thus $V_1$ and $V_2$ are invariant under the Reeb flow.

Let $P_j$ denote the first return map to the section $t_j=0$ in
$V_j$, which we identify with $\rho D$ via $\Phi_j(0,\cdot)$.
The first return occurs when $t_j$ increases by one. If $z_2^0$
and $z_1^0$ are the respective initial points, \eqref{eq:trajectory}
gives
\begin{equation}\label{eq:sections}
 P_1(z_2^0)=\rho f_{H_1}(z_2^0/\rho),\qquad
 P_2(z_1^0)=\rho f_{H_2}(z_1^0/\rho).
\end{equation}
Thus the dilation $w\mapsto\rho w$ conjugates $f_{H_j}$ to $P_j$.
By Proposition~\ref{prop:disk}, every periodic Reeb orbit in $V_j$
is hyperbolic. Outside $V_1\cup V_2$, the Reeb flow agrees with
the original ellipsoid flow and both coordinates are nonzero.
Since $\alpha$ is irrational, there are no periodic orbits there.
This completes the proof.
\end{proof}

\section{Changing the type of a periodic orbit}\label{sec:local}

In this section, let $H$ be a smooth Hamiltonian on $\T\times D$
such that $H(t,w)=\pi\beta|w|^2$ for $|w|\ge4/5$, where $\beta$
is irrational. Let $Q$ be a positive integer.

Suppose that all periodic points of $f_H$ of period less than $Q$
are hyperbolic. We wish to perturb $H$ so that this holds for all
periods less than $2Q$, while leaving the orbits of period less
than $Q$ unchanged.

We first use Lemma~\ref{lem:sard} to make all fixed points of $f_H^m$
non-degenerate for $Q\le m<2Q$. There are then only finitely many
such points. The main step is to make the remaining elliptic orbits
negative hyperbolic without changing the trajectories themselves.
We explain this step first.

\subsection{An estimate for a linear Hamiltonian system}

Let $p(t)$ be a solution of \eqref{eq:ham} such that $p(0)$ has least
period $q$, where $Q\le q<2Q$. The derivative $Df_H^q(p(0))$ is the
time-$q$ map of the linear equation
\[
 \dot v(t)=JA(t)v(t),\qquad A(t)=D_w^2H(t,p(t)).
\]
Suppose that we add a function $W$ to $H$ such that
$\nabla_w W(t,p(t))=0$ for all $t$. Then $p$ still solves
\eqref{eq:ham} for $H+W$, but $A(t)$ in the linear equation is
replaced by $A(t)+D_w^2W(t,p(t))$. We first ask how much we need
to change $A$ to make the orbit negative hyperbolic.

For a smooth $q$-periodic family $A(t)$ of symmetric $2\times2$
matrices, we use the following notation.
\[
 \dot\Phi_A=JA(t)\Phi_A,\qquad \Phi_A(0)=\Id,\qquad M(A)=\Phi_A(q).
\]
Since $\tr(JA)=0$, we have $\det\Phi_A(t)=1$. In particular,
$\det(\Id-M(A))=2-\tr M(A)$. Thus the orbit is non-degenerate
if and only if $\tr M(A)\ne2$, and it is negative hyperbolic if
and only if $\tr M(A)<-2$.

When the trace reaches $-2$, the double cover becomes degenerate.
This causes no difficulty here, since its period $2q$ is at least
$2Q$. We use the operator norm unless otherwise stated.

\begin{lemma}\label{lem:linear}
Suppose that $-2\le\tr M(A)<2$. For any $\eps>0$ there exists a
smooth map $B\colon\R\to\R^{2\times 2}$ with $B(t)^\trans=B(t)$ and
$B(t+q)=B(t)$ for all $t\in\R$ such that
\begin{align}
     \|B\|_\infty &<\pi/q+\eps, \label{eq:B}\\
     \tr M(A+uB)&<2\qquad(0\le u\le 1), \label{eq:path}\\
     \tr M(A+B)&<-2. \label{eq:negative}
\end{align}
If $M(A)$ is conjugate in $\SL(2,\R)$ to $R_\theta$ with
$0<\theta<\pi$, we can also require $B(t)\ge-\eps\Id$.
\end{lemma}

\begin{proof}[Proof of Lemma~\ref{lem:linear}]
We first add $s_*\Id$ to $A$ so that both eigenvalues of the return
matrix become $-1$, with $|s_*|<\pi/q$. We then make an arbitrarily
small further perturbation to separate the two eigenvalues on the
negative real axis.

\medskip
\noindent\textit{Step 1. }
Let $\Phi_s(t)=\Phi_{A+s\Id}(t)$ and $M_s=\Phi_s(q)$. We first
compute $\partial_s M_s$. Differentiating
$\dot\Phi_s=J(A+s\Id)\Phi_s$ with respect to $s$, we obtain
\[
 \frac{d}{dt}(\partial_s\Phi_s)
 =J(A+s\Id)\partial_s\Phi_s+J\Phi_s.
\]
To eliminate the first term on the right, write
$\partial_s\Phi_s=\Phi_sY_s$. Then
\[
 J(A+s\Id)\Phi_sY_s+\Phi_s\dot Y_s
 =J(A+s\Id)\Phi_sY_s+J\Phi_s.
\]
Thus $\dot Y_s=\Phi_s^{-1}J\Phi_s$. For any
$P=\left(\begin{smallmatrix}a&b\\ c&d\end{smallmatrix}\right)
\in\SL(2,\R)$, we have
\[
 P^{-1}J=\begin{pmatrix}-b&-d\\ a&c\end{pmatrix}=JP^\trans.
\]
Since $\det\Phi_s=1$, it follows that
\[
 \frac{d}{dt}(\Phi_s^{-1}\partial_s\Phi_s)
 =\dot Y_s=J\Phi_s^\trans\Phi_s .
\]
We have $Y_s(0)=0$ since $\Phi_s(0)=\Id$ for every $s$.
Integrating over $[0,q]$ and using $\partial_sM_s=M_sY_s(q)$, we get
\[
 \partial_s M_s=M_sJG_s,\qquad
 G_s=\int_0^q\Phi_s(t)^\trans\Phi_s(t)\,dt .
\]

Suppose first that $|\tr M_0|<2$. On the connected component of
$\{s\mid |\tr M_s|<2\}$ containing zero, we choose
$\theta=\theta(s)\in(0,2\pi)$ so that
\[
 2\cos\theta=\tr M_s,\qquad
 \operatorname{sign}(\sin\theta)=\operatorname{sign}((M_s)_{21}).
\]
Since $M_s$ has no real eigenvalues, its lower left entry $(M_s)_{21}$
cannot vanish. Thus $\theta(s)$ is smooth and stays in either
$(0,\pi)$ or $(\pi,2\pi)$.

We show that $M_s=C_sR_\theta C_s^{-1}$ for some
$C_s\in\SL(2,\R)$. Since $\tr M_s=2\cos\theta$, we can write
\[
 M_s=\cos\theta\,\Id+\sin\theta\,N_s,\qquad
 N_s=\begin{pmatrix}a&b\\ c&-a\end{pmatrix}.
\]
Our choice of $\theta$ gives $c=(M_s)_{21}/\sin\theta>0$. Also,
$1=\det M_s=\cos^2\theta-(a^2+bc)\sin^2\theta$, so $a^2+bc=-1$.
Set
\[
 C_s=\frac{1}{\sqrt c}\begin{pmatrix}1&a\\ 0&c\end{pmatrix}.
\]
Then $\det C_s=1$ and
\[
 N_sC_s=\frac{1}{\sqrt c}\begin{pmatrix}a&a^2+bc\\ c&0\end{pmatrix}
 =\frac{1}{\sqrt c}\begin{pmatrix}a&-1\\ c&0\end{pmatrix}=C_sJ.
\]
Thus $M_sC_s=C_s(\cos\theta\,\Id+\sin\theta\,J)=C_sR_\theta$.

We now compute $\theta'(s)$. Differentiating $2\cos\theta(s)=\tr M_s$
and using the cyclic property of the trace and $C_s^{-1}J=JC_s^\trans$,
we obtain
\begin{align*}
 -2\sin\theta\,\theta'(s)
 &=\tr(M_sJG_s)\\
 &=\tr(R_\theta C_s^{-1}JG_sC_s)\\
 &=\tr(R_\theta JC_s^\trans G_sC_s)\\
 &=-\sin\theta\,\tr(C_s^\trans G_sC_s).
\end{align*}
For the last equality, we used $R_\theta J=\cos\theta\,J-\sin\theta\,\Id$
and $\tr(JC_s^\trans G_sC_s)=0$. The latter holds because $J$ is
skew-symmetric and $C_s^\trans G_sC_s$ is symmetric.
Since $\sin\theta\ne0$, we conclude that
\begin{equation}\label{eq:speed}
 \theta'(s)=\tfrac12\tr(C_s^\trans G_sC_s)
 =\tfrac12\int_0^q\|\Phi_s(t)C_s\|_{\HS}^2\,dt\ge q .
\end{equation}
Here $\|\cdot\|_{\HS}$ denotes the Hilbert--Schmidt norm.
For the last inequality, note that if
$P=\left(\begin{smallmatrix}a&b\\ c&d\end{smallmatrix}\right)$
and $\det P=1$, then
\[
 \|P\|_{\HS}^2=a^2+b^2+c^2+d^2
 =(a-d)^2+(b+c)^2+2\ge2.
\]
We apply this to $P=\Phi_s(t)C_s$ for each $t$.

Since $\theta'(s)\ge q$, we move $s$ from zero in the positive
direction if $\theta(0)<\pi$ and in the negative direction if
$\theta(0)>\pi$. In either case, $\theta(s)$ moves towards $\pi$.
By \eqref{eq:speed}, the endpoint $s_*$ of the component in this
direction is finite. As $s$ approaches $s_*$, the angle tends to $\pi$.
Indeed, any other limit would give $|\tr M_{s_*}|<2$, contrary to
the definition of $s_*$. Thus
\[
 |s_*|\le|\pi-\theta(0)|/q<\pi/q,\qquad \tr M_{s_*}=-2 .
\]
If $\tr M_0=-2$, we simply take $s_*=0$.

\medskip
\noindent\textit{Step 2. }
Fix a real basis whose first vector is an eigenvector of $M_{s_*}$.
In this basis $M_{s_*}$ is upper triangular with both diagonal
entries equal to $-1$. Let $L$ be the linear map whose matrix in
this basis is $\diag(h,-h)$. Then $M_{s_*}e^L$ has eigenvalues
$-e^h$ and $-e^{-h}$, so
\[
 \tr(M_{s_*}e^L)=-e^h-e^{-h}<-2\qquad(h\ne0).
\]

To realize $M_{s_*}e^L$ as the return matrix, choose a smooth
function $\zeta$ on $[0,q]$ equal to zero near $0$ and to one near $q$.
Set
\[
 \Psi(t)=\Phi_{s_*}(t)e^{\zeta(t)L},\qquad
 T(t)=\Phi_{s_*}(t)L\Phi_{s_*}(t)^{-1}.
\]
Then $\Psi(0)=\Id$, $\Psi(q)=M_{s_*}e^L$ and
\begin{align*}
 \dot\Psi
 &=J(A+s_*\Id)\Psi+\zeta'\Phi_{s_*}L e^{\zeta L}\\
 &=J(A+s_*\Id)\Psi+\zeta' T\Psi .
\end{align*}
Thus $\Psi$ is the fundamental solution for $A+s_*\Id+B_0$, where
\begin{equation}\label{eq:endpoint}
 B_0(t)=-\zeta'(t)JT(t)
 =-\zeta'(t)J\Phi_{s_*}(t)L\Phi_{s_*}(t)^{-1}.
\end{equation}
Since $T(t)$ is conjugate to $L$, we have $\tr T(t)=\tr L=0$.
Writing $T(t)$ in the standard basis, we see that
\[
 T(t)=\begin{pmatrix}a&b\\c&-a\end{pmatrix}
 \quad\Longrightarrow\quad
 -JT(t)=\begin{pmatrix}c&-a\\-a&-b\end{pmatrix}.
\]
Hence $B_0(t)$ is symmetric. It vanishes near $0$ and $q$ and
therefore extends smoothly with period $q$.

Let $B=s_*\Id+B_0$. We check \eqref{eq:path} along the whole
segment $A+uB$. By Step 1,
\[
 \max_{0\le u\le1}\tr M_{us_*}<2.
\]
Since $L$ is linear in $h$, we have $\|B_0\|_\infty\to0$ as $h\to0$.
By continuous dependence of the fundamental solution on the coefficients,
$\tr M(A+uB)$ converges to $\tr M_{us_*}$ uniformly for $u\in[0,1]$.
Thus \eqref{eq:path} holds for all sufficiently small $h$.
Choose such an $h\ne0$ with $\|B_0\|_\infty<\eps$. Then
\[
 \|B\|_\infty\le |s_*|+\|B_0\|_\infty<\pi/q+\eps,\qquad
 \tr M(A+B)=\tr(M_{s_*}e^L)<-2.
\]

Finally, suppose that $M_0=PR_\varphi P^{-1}$ for some
$P\in\SL(2,\R)$ and $0<\varphi<\pi$. If the second row of $P$ is
$(c,d)$, then
\[
 (M_0)_{21}=\sin\varphi\,(PJP^{-1})_{21}
 =(c^2+d^2)\sin\varphi>0 .
\]
Thus our choice of the angle gives $\theta(0)=\varphi\in(0,\pi)$.
In Step 1 we therefore increased $s$ from zero, so $s_*>0$.
Since $B_0(t)$ is symmetric, we obtain
\[
 B(t)=s_*\Id+B_0(t)
 \ge (s_*-\|B_0\|_\infty)\Id\ge -\eps\Id .
 \qedhere
\]
\end{proof}

\subsection{A perturbation near finitely many periodic orbits}

Let $p(t)$ be a solution of \eqref{eq:ham} such that $p(0)$ has least
period $q$ under $f_H$. We identify its orbit with the simple closed curve
\[
 \R/q\Z\longrightarrow\T\times D,\qquad t\longmapsto(t\bmod 1,p(t)).
\]
For each $t$, this curve meets the disk over $t\bmod1$ at the $q$
distinct points $p(t+j)$, $0\le j<q$.

We will realize the matrix $B$ in Lemma~\ref{lem:linear} as the
spatial Hessian of a perturbation $W$ along this curve. We must
ensure that no new periodic point of period less than $2Q$ appears
near the curve. This is where we use \eqref{eq:path} for all
$u\in[0,1]$.

The bound on $D_w^2W$ in the next lemma will ensure strict convexity
of the hypersurface. To prove $C^2$ convergence of the Hamiltonians,
we also need a bound on the full Hessian $D^2W$ in $(t,x,y)$.

\Needspace{19\baselineskip}
\begin{lemma}\label{lem:tube}
Let $Q$ be a positive integer. Choose finitely many distinct simple
orbits of $f_H$ in the interior of $D$ with least periods $Q\le q<2Q$.
Suppose $-2\le\tr Df_H^q(p(0))<2$ on each of them.
Let $V=\sup|\nabla_w H|$. For any $\eps>0$ there is a smooth function
$W$ supported in arbitrarily small disjoint neighborhoods of the
chosen curves in $\T\times D$ with the following properties.
\begin{enumerate}
\item Each chosen trajectory remains a solution for $H+W$, and the
corresponding orbit becomes negative hyperbolic.
\item For $1\le m<2Q$,
\[
                   \Fix(f_{H+W}^m)=\Fix(f_H^m).
\]
All the original trajectories of these periods are unchanged,
including their parametrizations.
\item The perturbation satisfies
\begin{equation}\label{eq:tube}
 \begin{aligned}
   \|W\|_{C^1}&<\eps,\\
   \|D_w^2W\|_\infty&<\pi/Q+\eps,\\
   \|D^2W\|_\infty&<(1+V^2)\pi/Q+\eps .
 \end{aligned}
\end{equation}
If each chosen return matrix is conjugate in $\SL(2,\R)$ to a
rotation $R_\theta$ with $0<\theta<\pi$, we may also require
$D_w^2W\ge-\eps\Id$.
\end{enumerate}
\end{lemma}

\begin{proof}[Proof of Lemma~\ref{lem:tube}]
For each chosen orbit, we fix a solution $p(t)$ and denote the
least period of $p(0)$ under $f_H$ by $q(p)$. We apply
Lemma~\ref{lem:linear} to $A(t)=D_w^2H(t,p(t))$ with $\eps$ replaced
by $\eps/(4(1+V^2))$. Let $B_p(t)$ be the resulting matrix.

\medskip
\noindent\textit{Step 1.}
We multiply the quadratic form with Hessian $B_p(t)$ by a function
of the distance from $p(t)$.

Let $\chi\colon\R\to[0,1]$ be a smooth function equal to one on
$(-\infty,-1]$ and to zero on $[0,\infty)$ with $\chi'<0$ on
$(-1,0)$. For $0<r<1$ and $L>1$, let
\begin{equation}\label{eq:profile}
 \xi(s)=\chi\left(\frac{\log(s/r)}{L}\right)\quad(s>0),
 \qquad \xi(0)=1 .
\end{equation}
Then $\xi(s)=1$ for $s\le re^{-L}$ and $\xi(s)=0$ for $s\ge r$.
We use the logarithm because the distance between two solutions
may change by a large factor in one period. As we will see in
Step 3, the change in the logarithm of this distance is bounded
independently of the initial distance.

For $t\in\R$ and $w\in D$, we set
\[
 h=w-p(t),\qquad W_p(t,w)=\tfrac12\langle B_p(t)h,h\rangle\,\xi(|h|).
\]
The function $W_p$ has period $q(p)$ in $t$. We set
\begin{equation}\label{eq:sum}
 W(t,w)=\sum_p\sum_{j=0}^{q(p)-1}W_p(t+j,w).
\end{equation}
Then $W$ has period one, since replacing $t$ by $t+1$ permutes the
terms of each inner sum.

By uniqueness of solutions, the points $p(t+j)$ in this sum are
distinct for each $t$. By compactness, the distances between them
have a uniform positive lower bound. Thus, for sufficiently small
$r$, the disks of radius $r$ around these points are disjoint and
contained in the interior of $D$. In particular, along each $p$,
\[
 W(t,p(t))=0,\qquad dW(t,p(t))=0,\qquad D_w^2W(t,p(t))=B_p(t).
\]
Hence $p$ is still a solution for $H+W$ and its return matrix is
$M(A+B_p)$. This proves (i) by \eqref{eq:negative}.

\medskip
\noindent\textit{Step 2.}
For each fixed $t$, the disks supporting the summands in
\eqref{eq:sum} are disjoint, so it suffices to estimate one summand.
We write $B=B_p$ and $s=|h|$. By
\eqref{eq:profile}, $s|\xi'(s)|+s^2|\xi''(s)|\le C/L$ for $s>0$.
Differentiating $W_p$ with $t$ fixed, we obtain
\begin{align}
 \nabla_w W_p
 &=\xi(s)Bh+\tfrac12\langle Bh,h\rangle\,\xi'(s)h/s
   =\xi(s)Bh+O(s/L),\label{eq:grad}\\
 D_w^2W_p&=\xi(s)B+O(1/L).\label{eq:hess}
\end{align}
Here the term containing $\xi'$ is zero near $s=0$.

To estimate the derivatives with respect to $t$ as well, we use
the differential $P(t)$ of the map $(t,w)\mapsto w-p(t)$, given by
$P(t)(a,v)=v-a\dot p(t)$. In the second derivative of $W_p$, every
term containing $\dot B,\ddot B$ or $\ddot p$ is $O(s)$. The remaining
term is $P(t)^\trans D_w^2W_p\,P(t)$. Thus for $s\le r$,
\eqref{eq:hess} gives
\begin{equation}\label{eq:fullhess}
 D^2 W_p=P(t)^\trans\big(\xi(s)B(t)\big)P(t)+O(1/L+r).
\end{equation}
The constants in these estimates are independent of $r$ and $L$.
Since $|\dot p(t)|\le V$, we have $\|P(t)\|^2=1+|\dot p(t)|^2\le1+V^2$.
Moreover, $\|W_p\|_{C^1}=O(r)$. Thus \eqref{eq:tube} follows from
\eqref{eq:B}, \eqref{eq:hess} and \eqref{eq:fullhess} by taking
$L$ sufficiently large and $r$ sufficiently small. The last assertion
of (iii) follows from the last assertion of Lemma~\ref{lem:linear}
and $0\le\xi\le1$.

\medskip
\noindent\textit{Step 3. }
Each chosen point of least period $q$ is isolated in $\Fix(f_H^q)$
by non-degeneracy. Since $2q\ge2Q$, no other positive multiple of
$q$ is less than $2Q$. Thus the point is also isolated in the finite
union $\bigcup_{1\le m<2Q}\Fix(f_H^m)$. Removing the chosen orbits
from this union leaves a compact set. The trajectories starting in
this set are disjoint from the chosen curves in $\T\times D$.
For sufficiently small $r$, $W$ vanishes near all these trajectories.

It remains to show that no new periodic point of period less than
$2Q$ appears. Suppose, to the contrary, that $w(t)$ is a new
$m$-periodic solution for $H+W$ with $m<2Q$. Then $w(t)$ must meet
the support of a summand in \eqref{eq:sum}. After shifting $p$, $A$
and $B_p$ by the same integer in time, we may assume that
$|w(t_0)-p(t_0)|\le r$ for some $t_0\in[0,m]$. Such a shift only
conjugates $M(A+uB_p)$, so \eqref{eq:path} still holds.

Let $h(t)=w(t)-p(t)$. Since $w$ and $p$ are distinct solutions of
the same equation, $h(t)\ne0$ for all $t$. By \eqref{eq:tube}, the
Lipschitz constant of $X_{H+W}$ in $w$ is bounded by a constant $K$
independent of $r$ and $L$. Hence
\[
 \left|\frac{d}{dt}|h(t)|\right|\le|\dot h(t)|
 =|X_{H+W}(t,w(t))-X_{H+W}(t,p(t))|\le K|h(t)|.
\]
For $s\le t$, set $g_+(u)=|h(s+u)|$ and $g_-(u)=|h(t-u)|$ for
$0\le u\le t-s$. Both functions satisfy $g_\pm'(u)\le K g_\pm(u)$.
By Gronwall's inequality, $g_\pm(t-s)\le e^{K(t-s)}g_\pm(0)$, that is,
\[
 |h(t)|\le e^{K(t-s)}|h(s)|,\qquad
 |h(s)|\le e^{K(t-s)}|h(t)|.
\]
Combining these two inequalities, we obtain for all $s,t$
\begin{equation}\label{eq:gronwall}
 e^{-K|t-s|}\le\frac{|h(t)|}{|h(s)|}\le e^{K|t-s|}.
\end{equation}
Taking $s=t_0$ and using $|h(t_0)|\le r$ and $m<2Q$, we obtain
$|h(t)|\le e^{2KQ}r$ on $[0,m]$. Since $w(m)=w(0)$,
\[
 |p(m)-p(0)|\le |h(m)|+|h(0)|\le2e^{2KQ}r .
\]
Both $p(m)$ and $p(0)$ belong to the same finite orbit of $f_H$.
Hence $p(m)=p(0)$ for sufficiently small $r$. Thus $q=q(p)$
divides $m$. Since $Q\le q\le m<2Q$, we obtain $m=q$.

The bound on $|h(t)|$ also shows that $w(t)$ stays away from all
the other disks in \eqref{eq:sum}. Let $u=\xi(|h(0)|)$. Taking
logarithms in \eqref{eq:gronwall} and using \eqref{eq:profile}, we obtain
\begin{equation}\label{eq:slow}
 |\xi(|h(t)|)-u|\le\|\chi'\|_\infty Kq/L\qquad(0\le t\le q).
\end{equation}
Thus replacing $\xi(|h(t)|)$ by the constant $u$ in \eqref{eq:grad}
changes the gradient by $O(|h(t)|/L)$ uniformly on $[0,q]$, even
when $w$ leaves the support of $W$. Subtracting the equations for
$w$ and $p$ and using Taylor's formula, we obtain
\[
 \dot h=J(A(t)+uB_p(t))h+O\big((r+L^{-1})|h|\big).
\]
We compare $h$ with the solution of the linear equation for $A+uB_p$
with the same initial value. By variation of constants and
\eqref{eq:gronwall},
\[
 |h(q)-M(A+uB_p)h(0)|\le C(r+L^{-1})|h(0)|.
\]
By \eqref{eq:path}, $\Id-M(A+uB_p)$ is invertible. Its inverse
and the transition matrices of the linear equation are uniformly
bounded, since $u\in[0,1]$ and there are only finitely many choices
of $p(0)$. Since $h(q)=h(0)$, it follows that
\[
 c|h(0)|\le |(\Id-M(A+uB_p))h(0)|\le C(r+L^{-1})|h(0)|
\]
for some $c,C>0$ independent of $r,L$. Since $h(0)\ne0$, this is
a contradiction for sufficiently small $r$ and sufficiently large
$L$. This completes the proof of (ii).
\end{proof}

\subsection{Non-degeneracy up to a fixed period}

We now describe the preliminary perturbation that we will use
before applying Lemma~\ref{lem:tube}.

\begin{lemma}\label{lem:sard}
Suppose that all periodic points of $f_H$ of period less than $Q$
are hyperbolic. There exists a smooth Hamiltonian $\widehat H$
arbitrarily close to $H$ in the $C^\infty$ topology such that
$\widehat H-H$ is supported in $\T\times\{|w|<4/5\}$ and vanishes
near the trajectories of these points. Moreover,
\[
 \Fix(f_{\widehat H}^m)=\Fix(f_H^m)\quad(1\le m<Q)
\]
and every fixed point of $f_{\widehat H}^m$ is non-degenerate
for $Q\le m<2Q$.
\end{lemma}

\begin{proof}[Proof of Lemma~\ref{lem:sard}]
Let $Q\le m<2Q$. Suppose that $w\in\Fix(f_H^m)$ has least period
$d<m$. Since $d$ divides $m$, we have $d\le m/2<Q$. Thus
$Df_H^m(w)$ is a power of a hyperbolic matrix. In particular, $w$
is already a non-degenerate fixed point of $f_H^m$. Each such point
is isolated in $\Fix(f_H^m)$. Removing all these isolated points
leaves a compact set consisting of the points of least period $m$.

Let $p(0)$ be a point of least period $m$. We first show that we can
move $f_H^m(p(0))$ in any direction by perturbing $H$ near the orbit.
Let $P(m,t)$ denote the linearized flow along $p$ from time $t$ to
time $m$. Differentiating the equation for $H+aV$ with the initial
point fixed, we obtain
\[
 \left.\frac{d}{da}\right|_{a=0} f_{H+aV}^m(p(0))
 =\int_0^m P(m,t)J\nabla_w V(t,p(t))\,dt .
\]
We want the right-hand side to equal a prescribed vector $e\in\R^2$.
Although $V$ must be $1$-periodic in $t$, we can arrange that only
the integral over $[0,1]$ contributes. Indeed, for each $t$ the points
$p(t),p(t+1),\ldots,p(t+m-1)$ are distinct.

Let $\tau$ be a smooth function supported in $(0,1)$ with integral
one. We define
\[
 V_e(t,w)=\tau(t)\psi_0(w-p(t))
 \langle-JP(m,t)^{-1}e,w-p(t)\rangle\qquad(0\le t\le1)
\]
and extend it with period one. Here $\psi_0$ is a smooth function
equal to one near zero. The annulus $|w|\ge4/5$ is invariant, and
$f_H$ is an irrational rotation there. Thus $|p(t)|<4/5$ for all
$t$. We take the support of $\psi_0$ so small that $V_e$ is supported in
$\T\times\{|w|<4/5\}$ and vanishes near the orbits of period less
than $Q$ and near $(t,p(t+j))$ for $1\le j<m$ and $t\in\supp\tau$.
Then the integrand is $\tau(t)e$ on $[0,1]$ and zero on $[1,m]$.
Hence the derivative is $e$.

For two independent choices of $e$, the corresponding derivatives
remain linearly independent near $p(0)$. By compactness, finitely
many such functions $G_1,\ldots,G_N$ suffice for all $Q\le m<2Q$.
For $s\in\R^N$ and $w\in D$, let
\[
 H_s=H+\sum_{\ell=1}^N s_\ell G_\ell,\qquad
 F_m(s,w)=f_{H_s}^m(w)-w .
\]
At a zero $(0,w)$ of $F_m$, $D_sF_m$ is surjective if $w$ has
least period $m$, and $D_wF_m$ is invertible otherwise. Thus, by
compactness of $D$, $DF_m$ is surjective at every zero for $s$ in
a sufficiently small neighborhood of zero.

In this neighborhood, $Z_m=F_m^{-1}(0)$ is a manifold of dimension
$N$. We consider the projection $\pi_m\colon Z_m\to\R^N$ given by
$\pi_m(s,w)=s$. Since
\[
 \ker D\pi_m(s,w)=\{0\}\times\ker(Df_{H_s}^m(w)-\Id),
\]
$s$ is a regular value of $\pi_m$ if and only if every fixed point
of $f_{H_s}^m$ is non-degenerate. By Sard's theorem, the finitely
many projections $\pi_m$ have a common regular value arbitrarily
close to zero.

Finally, for $m<Q$, $f_{H_s}^m$ agrees with $f_H^m$ on a neighborhood
of $\Fix(f_H^m)$, since the perturbations vanish near these orbits.
On the complement of this neighborhood, $|f_H^m(w)-w|$ is bounded
away from zero. Thus no new fixed point appears for sufficiently small
$s$. Taking $\widehat H=H_s$ completes the proof.
\end{proof}

\Needspace{10\baselineskip}
\section{Construction of the Hamiltonians}\label{sec:disk}

We now prove Proposition~\ref{prop:disk}. Let $\beta=\alpha$ or
$1/\alpha$.

The Hessian of $\pi\beta|w|^2$ is $2\pi\beta\Id$. If we apply
Lemma~\ref{lem:tube} with $Q=1,2,4,\ldots$, the terms $\pi/Q$ in
\eqref{eq:tube} sum to $2\pi$. This estimate does not give the
required lower bound. We therefore treat periods one and two
separately and start the induction with $Q=3$. The sum is then
$2\pi/3$.

\Needspace{10\baselineskip}
\subsection{The fixed point and the orbit of period two}

\begin{lemma}\label{lem:initial}
For each $\beta\in\{\alpha,\alpha^{-1}\}$, there exists a smooth
Hamiltonian $H^{(0)}\colon\T\times D\to\R$ such that
\begin{equation}\label{eq:budget}
 H^{(0)}(t,w)=\pi\beta|w|^2\quad\text{for }|w|\ge4/5,\qquad
 D_w^2H^{(0)}(t,w)\ge\frac{19\pi}{20}\Id\quad\text{on }\T\times D.
\end{equation}
The time-one map $f_{H^{(0)}}$ has exactly one fixed point, namely
the origin, and exactly one orbit of least period two.
Both orbits are negative hyperbolic.
\end{lemma}

\begin{proof}[Proof of Lemma~\ref{lem:initial}]
Depending on $\beta$, we set
\begin{equation}\label{eq:parameters}
 (c,\sigma)=
 \begin{cases}
 (1/2,1)&\text{if }\beta=\alpha,\\
 (3/2,-1)&\text{if }\beta=1/\alpha .
 \end{cases}
\end{equation}
In coordinates rotating at speed $2\pi c$, we use an autonomous
Hamiltonian with a saddle at the origin and two other critical points
$v$ and $-v$. Since $R_{2\pi c}=-\Id$, these two points are interchanged
by the time-one map in the original coordinates. We then apply
Lemma~\ref{lem:tube} only to this orbit of period two.

\medskip
\noindent\textit{Step 1.}
Let $b=2\pi|\beta-c|$ and $\eta=\pi/100$. By our choice of $c$
and $\sigma$, we have $2\pi c+\sigma b=2\pi\beta$ and $\eta<b<\pi$.
Fix $0<r_0<1/4$ and let $\xi$ be the function in \eqref{eq:profile}
with $r=r_0$. For $w=(x,y)$ and $s=|w|$, we define
\[
 a(s)=(b+\eta)\xi(s),\qquad K(x,y)=\tfrac12 b|w|^2-\tfrac12 a(s)x^2.
\]
Then $K=\tfrac12(-\eta x^2+by^2)$ near the origin and
$K=\tfrac12 b|w|^2$ for $s\ge r_0$. By the same calculation as in
\eqref{eq:hess}, we have $D^2K=\diag(b-a(s),b)+O(1/L)$. Since
$-\eta\le b-a(s)\le b<\pi$, for sufficiently large $L$ we obtain
\begin{equation}\label{eq:K}
 D^2K\ge-2\eta\Id,\qquad \|D^2K\|_\infty<\pi .
\end{equation}

We next determine the nonzero critical points of $K$.
For $s>0$, we have $K_y(x,y)=(b-a'(s)x^2/(2s))y$. Since $a'\le0$,
this vanishes only on the $x$-axis. On this axis, $s=|x|$ and
$K_x(x,0)=x(b-a(s)-sa'(s)/2)$. Thus, by \eqref{eq:profile}, the
points $(\pm s,0)$ with $s>0$ are critical if and only if
\[
 F_L(\ell):=\chi(\ell)+\frac{\chi'(\ell)}{2L}=\frac b{b+\eta},
 \qquad \ell=\frac{\log(s/r_0)}L .
\]
Since $\chi$ takes the value $b/(b+\eta)$ only once and has negative
derivative there, the same holds for $F_L$ for large $L$. Indeed,
$F_L\to\chi$ in $C^1$ and $F_L=\chi$ outside $[-1,0]$.
Let $\ell_L$ be the unique solution of the above equation.

For $v=(r_0 e^{L\ell_L},0)$ and $S=D^2K(v)=D^2K(-v)$, we have
\[
 K_{xx}(v)=-\frac{b+\eta}{L}F'_L(\ell_L)>0,\qquad
 K_{xy}(v)=0,\qquad b\le K_{yy}(v)<\pi .
\]
In particular, $S$ is positive definite. Since $K_{xx}(v)=O(1/L)$,
we can take $L$ sufficiently large so that
\begin{equation}\label{eq:smallangle}
 0<2\sqrt{\det S}<\pi .
\end{equation}

\medskip
\noindent\textit{Step 2. We determine the points of periods one and two.}
Let $U(t)=R_{-2\pi ct}$ and define
\begin{equation}\label{eq:model}
 H^*(t,w)=\pi c|w|^2+\sigma K(U(t)w).
\end{equation}
Since $U(t+1)=-U(t)$ and $K$ is even, $H^*$ has period one in $t$.
Moreover, for $|w|\ge r_0$, we have
$H^*(t,w)=(\pi c+\sigma b/2)|w|^2=\pi\beta|w|^2$.

Let $w(t)$ solve \eqref{eq:ham} for $H^*$. Setting $u(t)=U(t)w(t)$,
we obtain
\[
 \dot u=-2\pi cJu+U(t)\big(2\pi cJw+
 \sigma JU(t)^\trans\nabla K(u)\big)=\sigma J\nabla K(u).
\]
Let $\varphi^t$ denote the flow of this autonomous equation.
Since $w(t)=R_{2\pi ct}\varphi^t(w(0))$, taking $t=1$ and $2$ gives
\[
 f_{H^*}=-\varphi^1,\qquad f_{H^*}^2=\varphi^2 .
\]

We claim that $\Fix(\varphi^2)$ consists precisely of the critical
points of $K$. If $u(2)=u(0)$, then $\dot u$ is $2$-periodic and
has mean zero on $[0,2]$. By Wirtinger's inequality and the equation
for $u$,
\[
 \pi\|\dot u\|_{L^2}\le\|\ddot u\|_{L^2}
 \le\|D^2K\|_\infty\|\dot u\|_{L^2}.
\]
By \eqref{eq:K}, $\dot u=0$. Hence $\Fix(f_{H^*}^2)=\{0,v,-v\}$,
and $f_{H^*}=-\varphi^1$ fixes $0$ and interchanges $v$ and $-v$.

\medskip
\noindent\textit{Step 3.}
Since $0$ and $v$ are critical points of $K$, we have
\[
 Df_{H^*}(0)=-\exp(\sigma J\diag(-\eta,b)),\qquad
 Df_{H^*}^2(v)=\exp(2\sigma JS).
\]
The eigenvalues of $Df_{H^*}(0)$ are $-e^{\pm\sqrt{\eta b}}$.
Thus the fixed point is already negative hyperbolic.
On the other hand, for $C=(\det S)^{1/4}S^{-1/2}\in\SL(2,\R)$, we have
\[
 C^{-1}JSC=JC^\trans SC=\sqrt{\det S}\,J,\qquad
 C^{-1}Df_{H^*}^2(v)C=R_{2\sigma\sqrt{\det S}} .
\]
Hence, by \eqref{eq:smallangle}, the orbit $\{v,-v\}$ is elliptic.
We apply Lemma~\ref{lem:tube} to this orbit with $Q=2$ and $\eps=\eta$.
We take the support of $W$ inside $|w|<4/5$ and away from the origin.
Let $H^{(0)}=H^*+W$. Then $H^{(0)}=\pi\beta|w|^2$ for $|w|\ge4/5$.
By Lemma~\ref{lem:tube} (i) and (ii), the orbit $\{v,-v\}$ becomes
negative hyperbolic and no new point of period one or two appears.
The return matrix at the origin is unchanged.

It remains to prove the Hessian estimate in \eqref{eq:budget}.
By \eqref{eq:model},
\[
 D_w^2H^*(t,w)=2\pi c\Id+\sigma U(t)^\trans D^2K(U(t)w)U(t).
\]
Suppose first that $c=1/2$. Then $\sigma=1$ and, by \eqref{eq:K},
$D_w^2H^*\ge(\pi-2\eta)\Id$. In this case the rotation angle
$2\sqrt{\det S}$ lies in $(0,\pi)$. Thus we can use the last
assertion of Lemma~\ref{lem:tube} and take $D_w^2W\ge-\eta\Id$.
It follows that $D_w^2H^{(0)}\ge(\pi-3\eta)\Id$.

If $c=3/2$, then $D_w^2H^*\ge2\pi\Id$ by \eqref{eq:K}. In this case
the estimate $\|D_w^2W\|_\infty<\pi/2+\eta$ in \eqref{eq:tube} gives
$D_w^2H^{(0)}\ge(3\pi/2-\eta)\Id$. Since $\eta=\pi/100$,
\eqref{eq:budget} holds in both cases. This completes the proof.
\end{proof}

\Needspace{9\baselineskip}
\subsection{The induction and the limit}

\begin{proof}[Proof of Proposition~\ref{prop:disk}]
Let $Q_j=3\cdot2^j$ for $j\ge0$. We construct a sequence of smooth
Hamiltonians $H^{(j)}$ such that all the periodic points of
$f_j:=f_{H^{(j)}}$ of period less than $Q_j$ are hyperbolic.
Since $Q_0=3$, Lemma~\ref{lem:initial} gives the base case.
Throughout the construction, we keep $H^{(j)}(t,w)=\pi\beta|w|^2$
for $|w|\ge4/5$.

\medskip
\noindent\textit{Step 1. }
For $1\le m<Q_j$, the set $\Fix(f_j^m)$ will remain unchanged
at all subsequent steps. A point outside this set might nevertheless
become a fixed point of $f_H^m$ in the limit. To rule this out,
we control the $C^1$ norm of the perturbations as follows.

Once $H^{(j)}$ is fixed, we choose $e_j>0$ with $e_0<\pi/40$
and $e_j<e_{j-1}/2$ for $j\ge1$. We take $e_j$ so small that the
following implication holds for every $1\le m<Q_j$ and every
$G\in C^2(\T\times D)$ with $G(t,w)=\pi\beta|w|^2$ for $|w|\ge4/5$.
\[
 \|G-H^{(j)}\|_{C^1}<2e_j
 \quad\Longrightarrow\quad
 \Fix(f_G^m)\subset
 \left\{x\in D\ \bigg|\ \dist(x,\Fix(f_j^m))<\frac1{j+1}\right\}.
\]
Indeed, outside this neighborhood, $|f_j^m(x)-x|$ is bounded away
from zero by compactness. Applying Gronwall's inequality with the
Lipschitz constant of $X_{H^{(j)}}$ in $w$, we see that $f_G^m\to f_j^m$
uniformly as $G\to H^{(j)}$ in $C^1$. We can therefore choose a
single $e_j$ for the finitely many values of $m$.

We first apply Lemma~\ref{lem:sard} to $H^{(j)}$ with $Q=Q_j$.
Let $\widehat H^{(j)}$ be the resulting Hamiltonian. We may assume
that $\|\widehat H^{(j)}-H^{(j)}\|_{C^2}<e_j/2$.
For $Q_j\le m<2Q_j$, every fixed point of $f_{\widehat H^{(j)}}^m$
is non-degenerate. Thus there are only finitely many such points.
If an orbit of least period in this range is elliptic, the trace
of its return matrix belongs to $[-2,2)$.

We next apply Lemma~\ref{lem:tube} to all these elliptic orbits
simultaneously with $\eps=e_j/2$. We take the support of the
perturbation away from the other orbits of period less than $2Q_j$
and from $|w|\ge4/5$. We denote the resulting Hamiltonian by
$H^{(j+1)}$. By (i) and (ii) of the lemma, all the periodic
points of $f_{j+1}$ of period less than
$Q_{j+1}=2Q_j$ are hyperbolic. Moreover, both perturbations vanish
near the orbits of period less than $Q_j$. Hence for $1\le m<Q_j$,
\begin{equation}\label{eq:freeze}
 \Fix(f_{j+1}^m)=\Fix(f_j^m),\qquad
 Df_{j+1}^m(x)=Df_j^m(x)\quad(x\in\Fix(f_j^m)).
\end{equation}

\medskip
\noindent\textit{Step 2. }
By the choice of $\widehat H^{(j)}$ and \eqref{eq:tube}, we have
\begin{align}
 \|H^{(j+1)}-H^{(j)}\|_{C^1}&<e_j,\label{eq:small}\\
 \|D_w^2(H^{(j+1)}-H^{(j)})\|_\infty&<\pi/Q_j+e_j.\label{eq:loss}
\end{align}
By \eqref{eq:small} and the bound on
$\|\widehat H^{(j)}-H^{(j)}\|_{C^2}$, the constants
$V=\|\nabla_w\widehat H^{(j)}\|_\infty$ in Lemma~\ref{lem:tube}
are bounded by $V_*=\|\nabla_w H^{(0)}\|_\infty+\sum_{i\ge0}e_i$.
Thus the last inequality in \eqref{eq:tube} gives
\[
 \|D^2(H^{(j+1)}-H^{(j)})\|_\infty
 \le(1+V_*^2)\pi/Q_j+e_j .
\]
Since $\sum_j1/Q_j$ and $\sum_j e_j$ are finite, $H^{(j)}$ converges
in $C^2$ to a Hamiltonian $H$.

For the lower bound on $D_w^2H$, we use \eqref{eq:loss}, which
does not involve the factor $1+V_*^2$. By \eqref{eq:budget} and
the bound $\sum_j e_j<\pi/20$, we obtain
\[
 D_w^2H\ge
 \left(\frac{19\pi}{20}-\frac{\pi}{20}
       -\sum_{j\ge0}\frac{\pi}{3\cdot2^j}\right)\Id
 =\frac{7\pi}{30}\Id>\frac{\pi}{5}\Id .
\]

\medskip
\noindent\textit{Step 3.}
Let $m$ be a positive integer. Choose $N$ so that $m<Q_N$ and
let $\mathcal P_m=\Fix(f_N^m)$. By \eqref{eq:freeze},
$\Fix(f_j^m)=\mathcal P_m$ for all $j\ge N$. The derivatives on
$\mathcal P_m$ are also independent of $j$. Since $H^{(j)}\to H$
in $C^2$, the variational equation gives $f_j^m\to f_H^m$ in $C^1$.
Thus every point of $\mathcal P_m$ is a fixed point of $f_H^m$
with the same hyperbolic return matrix.

Conversely, let $x\in\Fix(f_H^m)$. By \eqref{eq:small}, we have
$\|H-H^{(j)}\|_{C^1}<\sum_{k\ge j}e_k\le2e_j$.
We can therefore apply the implication in Step~1 with $G=H$. This gives
\begin{equation}\label{eq:proximity}
 \dist(x,\mathcal P_m)=\dist(x,\Fix(f_j^m))<1/(j+1)
 \qquad(j\ge N).
\end{equation}
Letting $j\to\infty$, we obtain $x\in\mathcal P_m$ since
$\mathcal P_m$ is closed. Thus $\Fix(f_H^m)=\mathcal P_m$ for every
$m$. This completes the proof of Proposition~\ref{prop:disk}.
\end{proof}

\Needspace{10\baselineskip}
\pdfbookmark[1]{References}{references}

\bigskip
\noindent
\begin{minipage}{\textwidth}
\small
Research Institute for Mathematical Sciences\\
Kyoto University\\
Kyoto 606-8502, Japan\\[0.3em]
E-mail: \href{mailto:shibata@kurims.kyoto-u.ac.jp}
             {\nolinkurl{shibata@kurims.kyoto-u.ac.jp}}
\end{minipage}
\end{document}